\pdfoutput=1
\documentclass[12pt,a4paper]{article}
\usepackage[margin=29mm,top=25mm,bottom=26mm,headheight=15pt,headsep=14pt]{geometry}
\usepackage[T1]{fontenc}
\usepackage{lmodern,microtype,amsmath,amssymb,amsthm,booktabs,graphicx,xcolor,fancyhdr}
\definecolor{ink}{HTML}{172D45}
\definecolor{sea}{HTML}{006C68}
\definecolor{muted}{HTML}{465E72}
\usepackage[colorlinks=true,linkcolor=sea,citecolor=sea,urlcolor=sea]{hyperref}
\hypersetup{pdftitle={Slot trees and the additive configuration gap in bin packing},
  pdfauthor={Artem Ripatti},
  pdfsubject={Lower bounds for the additive integrality gap of the configuration LP},
  pdfkeywords={bin packing, cutting stock, skiving stock, bin covering, configuration LP, slot trees, Lean 4},
  pdfdisplaydoctitle}
\newtheorem{theorem}{Theorem}
\newtheorem{lemma}[theorem]{Lemma}
\newtheorem{prop}[theorem]{Proposition}
\newtheorem{corollary}[theorem]{Corollary}
\newcommand{\OPT}{\mathrm{OPT}}
\newcommand{\LP}{\mathrm{LP}}
\newcommand{\gap}{\operatorname{gap}}
\newcommand{\ce}[1]{\left\lceil #1\right\rceil}
\newcommand{\fl}[1]{\left\lfloor #1\right\rfloor}
\newcommand{\pg}{\clearpage}
\newcommand{\para}[1]{\par\medskip\noindent\textbf{\color{ink}#1}\enspace}
\newcommand{\parttitle}[1]{\section{#1}\markright{#1}}
\newcommand{\diagram}[4]{%
  \par\medskip\begingroup\centering
  #1\par\smallskip
  \refstepcounter{figure}\label{fig:#2}%
  \parbox{.98\linewidth}{\small\color{muted}\textbf{\color{sea}Figure \thefigure. #3} #4}\par
  \endgroup\medskip}
\renewcommand{\subsectionmark}[1]{}
\begin{document}
\thispagestyle{plain}
\begin{center}
{\LARGE\bfseries\color{ink} Slot trees and the additive\\[4pt] configuration gap in bin packing\par}
\vspace{8pt}
{\large\bfseries\color{ink}Artem Ripatti\par}
{\small Ufa University of Science and Technology\par}
{\small\href{mailto:ripatti@inbox.ru}{\texttt{ripatti@inbox.ru}}\par}
\vspace{4pt}
{\small\sffamily\color{muted}15 December 2026}
\end{center}
\begin{abstract}
For every sufficiently large $n$ we construct $n$ distinct rational
item sizes with configuration LP value $n/3$ and
additive gap $(1/4+o(1))\sqrt{\log n/\log\log n}$, both for bin
packing and for cutting stock. A slot tree produces three lists with
a perfect fractional matching. Any large enough integral matching
would force too many intervals through a common leaf, even after
arbitrary reassignment of their endpoints. A deficiency of $D$ triples
gives exactly $\ce{D/8}$ extra bins. The instances can be encoded in
$(n+1)(3n+8)$ bits. A further rescaling can bring all sizes arbitrarily
close to $1/3$. For skiving stock the coefficient is $1/8$ for both
pattern LPs. With \emph{exact volume}, where the total size and LP
value both equal $n/3$, we obtain lower bounds with coefficients
$1/8$ for packing and $1/16$ for skiving. We formalize all these
bounds in Lean~4.
\end{abstract}

\section*{Introduction}
\markright{Introduction}
\addcontentsline{toc}{section}{Introduction}

Write $\OPT$ for the least number of unit bins needed to pack the
items and $\LP$ for the configuration LP value. We write
$\gap=\OPT-\LP$, without rounding. In the range $(1/4,1/2)$ every pair
fits and no four items fit. All logarithms are natural.

\begin{theorem}\label{th:main}
For every sufficiently large integer $n$ there is an instance with
$n$ distinct rational item sizes in $(1/4,1/2)$ such that
\[
  \LP_{\rm BP}=\LP_{\rm CS}=\frac n3,\qquad
  \gap_{\rm BP}=\gap_{\rm CS}=
  \left(\frac14+o(1)\right)\sqrt{\frac{\log n}{\log\log n}}.
\]
BP forbids repeating an item in a configuration; CS allows repetitions.
\end{theorem}

The asymptotic equality describes our instances, so it gives a \emph{lower}
bound on the worst-case gap. Since $n/3\le\OPT\le\ce{n/2}$ here,
replacing $n$ by $\OPT$ leaves the leading coefficient unchanged.

\para{How close to one third?}
Replace each size $a_i$ by $1/3+\lambda(a_i-1/3)$ with the same
rational $0<\lambda<1$ for all items. For any triple, its total
size minus one is multiplied by $\lambda$. All pairs still fit and
no four items fit. Thus all sizes can be made arbitrarily close to
$1/3$ without changing either configuration family or creating ties.

\pg
\begingroup
\linespread{1.01}\selectfont
\subsection*{Background and route to the bound}
The terminology in the literature is not uniform: some papers on bin
packing use the cutting-stock relaxation. Since both formulations have
the same integer optimum and $\LP_{\rm CS}\le\LP_{\rm BP}$, we have
$\gap_{\rm BP}\le\gap_{\rm CS}$. Consequently, upper bounds for CS
and lower bounds for BP apply to both formulations.

Gilmore and Gomory~\cite{GG} introduced the cutting-stock formulation.
Marcotte~\cite{Marcotte} disproved the integer round-up property
$\OPT=\ce{\LP_{\rm CS}}$. Scheithauer and Terno~\cite{ST} studied
the modified property (MIRUP), $\OPT\le\ce{\LP_{\rm CS}}+1$.
The nested $(2,3)$-instances of Ripatti~\cite{Rip} have
$\gap_{\rm CS}$ arbitrarily close to $7/6$ from below.

Upper bounds on $\gap_{\rm CS}$ improved from
$O(\log^2\OPT)$ by Karmarkar and Karp~\cite{KK}, through
$O(\log\OPT\log\log\OPT)$ by Rothvoss~\cite{Rot}, to
$O(\log\OPT)$ by Hoberg and Rothvoss~\cite{HR}.
In the three-item case, Eisenbrand, P\'alv\"olgyi and Rothvoss~\cite{EPR}
bounded the BP gap in terms of the discrepancy of three permutations.
Their argument applies unchanged to CS, since it only requires that
each pattern contain at most three items, counted with multiplicity.
The counterexample of Newman and Nikolov~\cite{NN} to Beck's
conjecture reveals a barrier to such rounding. A lower bound for
methods that select rows of a given fractional solution does not
rule out a packing using other configurations.

OpenAI~\cite{OAI} used competing trees to disprove MIRUP, proving
unbounded gaps for both BP and CS. Doron-Arad~\cite[Theorem 1.3]{DA}
obtained $\gap_{\rm BP}=\Omega(\log^*\OPT)$ with all sizes arbitrarily
close to $1/3$. Following~\cite[Section 2]{DA}, we encode a transition
by an inequality $s'+\ell'\le e'$. We construct the three lists
directly, without the competing-trees theorem or a hardness reduction.

Mehta~\cite{Mehta} proved that $\gap_{\rm BP}$ is unbounded even
when both the total size and $\LP_{\rm BP}$ equal $n/3$; see also
Yuan, Teng and Sun~\cite[Section 9]{YTS}. The total size is a lower
bound on $\LP_{\rm CS}$, so the two LP values coincide.
Section~\ref{sec:volume} gives a quantitative bound for this
\emph{exact-volume} class by making every fractional row tight.
Section~\ref{sec:skiving} transfers both bounds to skiving stock
using Winnington's complement construction~\cite{Win}.

\para{The construction in five steps.}
\begin{description}\setlength{\itemsep}{3pt}\setlength{\topsep}{3pt}
\item[1. Geometry.] Put equal slots in each node of one tree. Stagger
the children so that even an interval with two new endpoints must
contain a whole child if it is long enough.
\item[2. Matching.] Sort starts, lengths and ends separately. Pairing
adjacent ranks halves the supply. Counting at a cut bounds overlap
from above; descending through the tree forces overlap from below.
\item[3. Packing.] Encode the three lists as item sizes. Account for
every other triple the numerical encoding admits.
\item[4. Growth.] Choose the branching needed at each depth and count
the items. This proves the lower bound with coefficient $1/8$.
\item[5. Larger groups.] Merge $t$ ranks at a time instead of two.
Letting $t$ grow slowly doubles the coefficient.
\end{description}

The note on page~\pageref{sec:lean} identifies the corresponding Lean
theorems and explains how the formal proof chooses the tree directly
from the prescribed item count.
\par\endgroup

\pg
\parttitle{Slot trees}\label{sec:tree}

A \emph{slot} is a closed interval on the real line. A node is a
\emph{row} of slots, not a single slot. The interval from the first
start to the last end of that row is the \emph{window} of the node.
Only horizontal position has a numerical meaning in our drawings.

Fix a height $h\ge1$ and positive integers
$b_0,\ldots,b_{h-1}$. The root has depth zero. Every node $v$ at
depth $r<h$ has $b_r$ slots, all of the same length $L_v$, separated
by unit gaps. Each slot contains the window of one child strictly in
its interior. The children are ordered from left to right. At depth
$h$ a child is just a point. We may set $b_h=1$ and $L_v=0$ there:
the resulting degenerate slot is never counted or put in a list.

For now the branching numbers $b_0,\ldots,b_{h-1}$ are arbitrary.
Section~\ref{sec:count} derives their values for the pair construction.

\para{Running example.} Take $h=2$ and $b_0=b_1=2$. There are three
internal nodes: the root and two children $A,B$. The numbers below are
computed in Sections~\ref{sec:post} and~\ref{sec:placement}.
\diagram{\includegraphics[width=.99\linewidth]{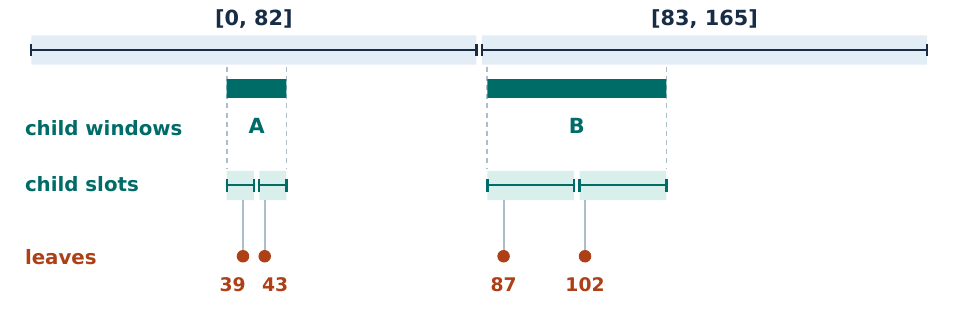}}%
  {basic}{Six slots on one line.}{The two root slots contain
the windows $[36,47]$ and $[84,117]$. Each window contains two
slots with one point in each. The four bottom numbers are global
coordinates, not distances measured from a parent.}

\begin{center}
\begin{tabular}{@{}lrrrr@{}}
\toprule
Node & First slot & Second slot & Slot length & Window width\\
\midrule
Root & $[0,82]$ & $[83,165]$ & 82 & 165\\
$A$ & $[36,41]$ & $[42,47]$ & 5 & 11\\
$B$ & $[84,100]$ & $[101,117]$ & 16 & 33\\
\bottomrule
\end{tabular}
\end{center}
This example separates two parameters that play different roles.
The number of slots depends only on the depth. The length of a slot
depends on its node: $A$ and $B$ have the same number of slots but
different lengths. We will use the disparity between lengths to
control reassignments across subtrees.

\pg
\subsection{Computing slot lengths and window widths}\label{sec:post}
We first compute slot lengths and window widths from the leaves up,
then place the windows from the root down (Section~\ref{sec:placement}).

Visit the internal nodes in \emph{postorder}: complete the child
subtrees from left to right, then visit the parent. Carry a single
number $M$, initially zero, through the entire traversal. A point
has width zero and does not change $M$.

At a node $v$ of depth $r$ write $b=b_r$. Let $w_1,\ldots,w_b$ be
the widths of its \emph{immediate} children. Compute
\begin{equation}\label{eq:L}
 L_v=M+\sum_{i=1}^{b}w_i+2b+1,\qquad
 W_v=b(L_v+1)-1,\qquad M\gets W_v .
\end{equation}
The three terms in $L_v$ pay for separation from the past, room for
the children and a margin. The last child can contribute both to $M$
and to the sum. In particular,
\begin{equation}\label{eq:post}
 u\text{ precedes }v\text{ in postorder}\quad\Longrightarrow\quad W_u<L_v,
\end{equation}
since $M$ strictly increases at each visit. This compares a \emph{whole
earlier window} with a \emph{single later slot}, even in different branches.

In Figure~\ref{fig:basic} we visit $A,B$, then the root. The first
length is $0+5=5$, so $M=11$. We do not reset $M$: the next length
is $11+5=16$, giving $M=33$. At the root we get
$L=33+(11+33)+5=82$.

\diagram{\includegraphics[width=.94\linewidth]{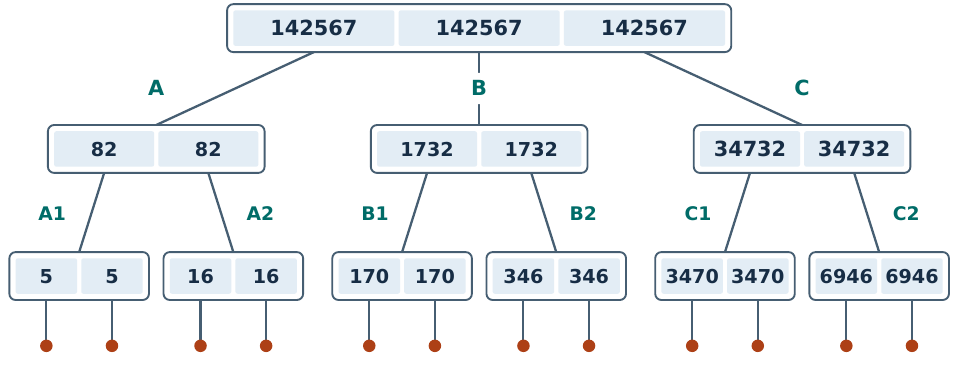}}%
  {tree}{How fast can the lengths grow?}{A separate
illustration with $h=3$ and $(b_0,b_1,b_2)=(3,2,2)$. Numbers inside
slots are lengths, not coordinates; the drawing is schematic.}

Here the first branch reproduces the previous example. Reading
the lengths in postorder gives
\[
  5,\ 16,\ 82,\ 170,\ 346,\ 1732,\ 3470,\ 6946,\ 34732,\ 142567.
\]
Only the lengths are illustrated: the odd root branching is not
used for the pair construction in Section~\ref{sec:lists}.

\pg
\subsection{Computing slot and window positions}\label{sec:placement}
We now place the children. In local coordinates for $v$, put $L=L_v$
and set $S_i=(i-1)(L+1)$, $E_i=S_i+L$. These are the endpoints of
slot $i$. To put the child windows in the slots, work from right to left:
\begin{equation}\label{eq:offset}
 o_b=1,\qquad o_i=o_{i+1}+w_{i+1}+2,\qquad
 J_i=[A_i,B_i]=[S_i+o_i,S_i+o_i+w_i].
\end{equation}
Translate child $i$ and everything in it into $J_i$, without rescaling.
The fit is strict since $o_i+w_i\le 2b-1+\sum_j w_j<L$.
With the root starting at zero we obtain all windows $I_v$ on one line.
For the running example the offsets at the root are $36,1$, and the
offsets at both children are $3,1$.

\diagram{\includegraphics[width=.96\linewidth]{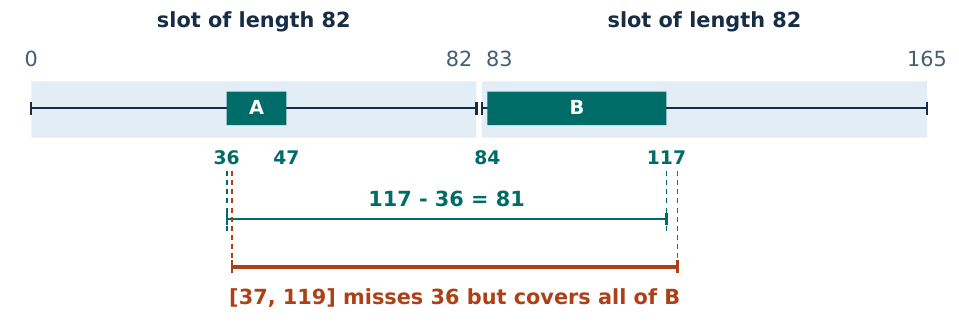}}%
  {ruler}{Slide a ruler of length 82.}{To miss the left
endpoint of $A$ the ruler can start just after 36. It then reaches
past 117, the right endpoint of $B$. The same argument works for a
ruler placed anywhere inside the root.}

\begin{lemma}[Staggering]\label{lem:ruler}
Every interval of length at least $L_v$ contained in $I_v$ contains
a whole child window. At the last internal level it contains a leaf.
\end{lemma}
\begin{proof}
Write the interval as $[s,e]$ in the coordinates of $v$.
Since $s\le E_b-L=S_b<A_b$, we can choose the first $i$ with
$s\le A_i$. If $i=1$, then $e\ge E_1>B_1$. Otherwise $s>A_{i-1}$.
The offsets were chosen to give exactly
\[
  B_i-A_{i-1}=L+1+o_i+w_i-o_{i-1}=L-1.
\]
Thus $e\ge s+L>B_i$. This proves $J_i\subseteq[s,e]$, also when
$w_i=0$.
\end{proof}
Neither endpoint of the interval needs to coincide with a slot
endpoint of $v$. This freedom is essential in Section~\ref{sec:leaf},
where we apply the lemma to intervals whose endpoints may come from
different slots in different subtrees.

\pg
\parttitle{Three lists and their deficiency}\label{sec:lists}
Each positive-length slot gives a row $(s,\ell,e)$ with $s+\ell=e$.
We first merge entries within each column. Primes denote the values
of the resulting labels: a start $s'$, a duration $\ell'$ and an end $e'$.

\para{The matching problem.}
There are $k$ labels of each kind. A \emph{job} may combine any
three labels, one of each kind, provided that
\begin{equation}\label{eq:job}
                     s'+\ell'\le e'.
\end{equation}
A matching $\mathcal M$ uses each label at most once. Its jobs may
overlap. Equal numerical values need not mean equal labels.
Write $d=k-|\mathcal M|$ for the number of jobs missing from this
matching. It leaves exactly $d$ unused labels in \emph{each} list.
The \emph{deficiency of the three lists} is the minimum possible
value of $d$, namely $D=k-\nu$, where $\nu$ is the maximum matching size.

\para{Pair adjacent ranks.}
Assume all $b_r$ for $r<h$ are even. Write $2k$ for the number of
slots. Sort each column independently in increasing order, breaking
ties arbitrarily. In each column merge ranks $1,2$ into one label,
ranks $3,4$ into another, and so on. Keep the smaller value in the
start and duration columns and the larger value in the end column.
Return each label to both original rows of its pair. In each row,
$s'\le s$, $\ell'=\ell$ and $e'\ge e$, so~\eqref{eq:job} holds.
Durations are unchanged because each node contributes an even
number of equal lengths.

\para{The six slots of Figure~\ref{fig:basic}.}
Read the middle block \emph{down each column}. Its line number is
a rank, not a slot number. Bold entries are retained. The outer
blocks use the same original row numbers.
\begin{center}
\setlength{\tabcolsep}{4pt}
\newcommand{\keep}[1]{\textbf{\color{sea}#1}}
\begin{tabular}{@{}crrr@{\hspace{18pt}}crrr@{\hspace{18pt}}crrrc@{}}
\toprule
\multicolumn{4}{c}{Original slots}&\multicolumn{4}{c}{Sorted lists}&
\multicolumn{5}{c}{After merging}\\
\cmidrule(r{9pt}){1-4}\cmidrule(r{9pt}){5-8}\cmidrule{9-13}
Row&$s$&$\ell$&$e$&Rank&$s$&$\ell$&$e$&Row&$s'$&$\ell'$&$e'$&Weight\\
\midrule
1&0  &82&82 &1&\keep{0} &\keep{5} &41        &1&0 &82&100&$1/2$\\
2&83 &82&165&2&36       &5        &\keep{47} &2&42&82&165&$1/2$\\
\cmidrule(r{9pt}){5-8}
3&36 &5 &41 &3&\keep{42}&\keep{16}&82        &3&0 &5 &47 &$1/2$\\
4&42 &5 &47 &4&83       &16       &\keep{100}&4&42&5 &47 &$1/2$\\
\cmidrule(r{9pt}){5-8}
5&84 &16&100&5&\keep{84}&\keep{82}&117       &5&84&16&100&$1/2$\\
6&101&16&117&6&101      &82       &\keep{165}&6&84&16&165&$1/2$\\
\bottomrule
\end{tabular}
\end{center}
For example, row 3 starts at $36$, paired with $0$, and ends at $41$,
paired with $47$. Its duration stays $5$. Thus $(36,5,41)$ becomes
$(0,5,47)$, even though no original slot had those endpoints.

\para{The fractional matching.}
In the right block, start $0$ occurs in rows 1 and 3, duration $82$
in rows 1 and 2, and end $100$ in rows 1 and 5. Every label occurs
exactly twice. Giving each row weight $1/2$ covers each label to
weight one. We call these $2k$ rows a \emph{double plan} of weight $k$.

\pg
\subsection{An upper bound at every cut (A)}\label{sec:cut}
Rows 2, 3 and 5 of the example are already a perfect matching.
Thus pairing alone need not cause any loss. To force a loss, we
will need enough slots at each node.

\begin{theorem}[Pairing theorem]\label{th:pair}
Let $q\ge1$ be an integer, $h=2q+1$, and $b_0,\ldots,b_{h-1}$ positive
even integers. Put $U_r=\sum_{p<r}b_p$. If
\begin{equation}\label{eq:branch}
                  b_r/2\ \ge\ q+hU_r \qquad(0\le r<h),
\end{equation}
then the three lists above have deficiency $D=q$.
\end{theorem}

Condition~\eqref{eq:branch} is sufficient. Section~\ref{sec:count}
derives an explicit formula for $b_r$ by taking equality at every depth.

Fix any matching $\mathcal M$ of $k-d$ jobs. Draw each job as the
entire interval $[s',e']$, which may be longer than its assigned
duration $\ell'$. Fix $x$ distinct from all original slot endpoints.
Let $a$ starts and $c$ ends of the original slots be to the left of
$x$. Then $a-c\le h$: at most one slot per depth covers $x$.

\diagram{\includegraphics[width=.94\linewidth]{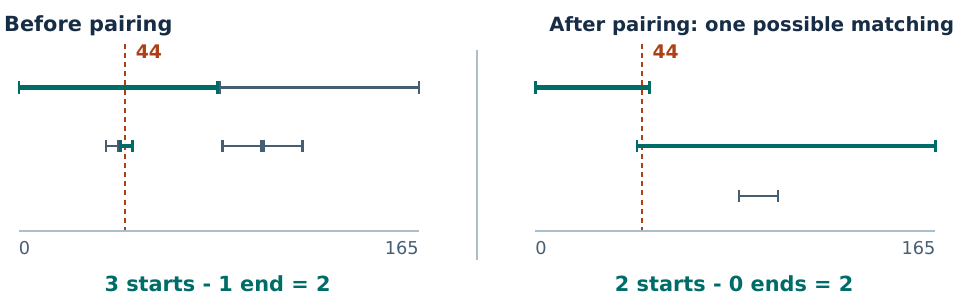}}%
  {cut}{A sweep at $x=44$ in the two-level example.}{The
right side shows rows 2, 3 and 5 after merging. Both panels have two
active intervals, although the two pairs of event counts differ.}

The number $P(x)$ of jobs containing $x$ is the number of used starts
on its left minus the number of used ends there. Pairing leaves
$\ce{a/2}$ starts and $\fl{c/2}$ ends on the left. Each unused start
on the left reduces the difference by one; each unused end there
increases it by one. There are only $d$ unused ends in all. Hence
\begin{equation}\label{eq:cut}
 P(x)\le\ce{a/2}-\fl{c/2}+d
 \le\fl{(a-c)/2}+1+d\le q+1+d .
\end{equation}
For a perfect matching the first inequality is an equality: the
overlap is determined by the two lists alone. No identities of the
original rows and no information about durations enter the bound.

Suppose henceforth that $d\le q-1$. Then \emph{every} such cut satisfies
\begin{equation}\label{eq:cap}
                            P(x)\le h-1 .
\end{equation}
We will use this very bound to force $h$ jobs through a single point.
For instance, when $h=3$ a perfect matching would have $P(x)\le 2$
everywhere. It remains to force three jobs to meet, even if they have
exchanged both endpoints.

\pg
\subsection{Forcing a long job into each window (B)}\label{sec:local}
The matching can move a duration to a different part of the line.
How many long jobs can have at least one endpoint outside a given window?

\begin{lemma}[Localization]\label{lem:local}
Under the assumptions of Theorem~\ref{th:pair}, let $\mathcal M$ be a
matching with $d=k-|\mathcal M|\le q-1$. For each internal node $v$,
some job in $\mathcal M$ has both endpoints in $I_v$ and assigned
duration at least $L_v$.
\end{lemma}
\begin{proof}
Fix $v$ at depth $r$ and write $I_v=[\alpha,\beta]$. Call a job
\emph{long} if $\ell'\ge L_v$. We count the long jobs in $\mathcal M$,
then exclude those ending after $\beta$ and, among the remaining
jobs, those starting before $\alpha$.

\para{How many long jobs are there?}
Let $T$ count the slots of all nodes visited \emph{after} $v$ in
postorder. By~\eqref{eq:post}, every one of these slots is longer
than $L_v$, and every earlier slot is shorter. The $b_r$ slots of
$v$ itself have length $L_v$. Pairing equal durations therefore gives
exactly $(b_r+T)/2$ long duration labels. At worst, all $d$ unused
durations are long. Thus $\mathcal M$ contains at least
\[
                        \frac{b_r+T}{2}-d
\]
long jobs. From now on we count only jobs already in $\mathcal M$.

\para{Ends too far right.}
An original slot ending after $\beta$ belongs either to a proper
ancestor of $v$ or to a subtree to the right of the path to $v$.
In both cases its node is visited after $v$. Thus all ends after
$\beta$ fall among the last $T$ ranks in the sorted list of original
ends. Since $T$ is even, exactly $T/2$ of these ranks are even
and hence retained. Even if all $T/2$ go to long jobs, at least
\[
               \frac{b_r+T}{2}-d-\frac T2=\frac{b_r}{2}-d
\]
long jobs satisfy $e'\le\beta$.

\para{Starts too far left.}
For a retained start $s'<\alpha$, follow the path from the root
to the node whose original slot starts at $s'$. Either the path
stops at a proper ancestor of $v$, or it branches off to the left
of the path to $v$. It cannot branch off to the right, and all
slots of $v$ and its descendants lie in $I_v$.

\para{Case 1. Slots on the path.}
At depth $p<r$, let the path to $v$ pass through slot $i_p$ of
the ancestor at that depth. Its first $i_p-1$ slots lie to the
left of $I_v$. Slot $i_p$ also starts before $\alpha$, since it
contains $I_v$ strictly inside it. Thus the ancestor itself supplies
at most $i_p$ starts, each usable only once. Over the whole path
this gives at most $\sum_{p<r}i_p\le\sum_{p<r}b_p=U_r$ jobs.

\pg
\para{Case 2. Subtrees to the left of the path.}
We now look \emph{inside} the first $i_p-1$ slots of each ancestor.
Mark the child in each of these slots. Every early start not counted
in Case~1 belongs to exactly one marked subtree: the marked child
is where the path to its original slot first diverges from the path
to $v$. In Figure~\ref{fig:frontier} the root contributes subtrees 1
and 2, and the next ancestor contributes subtree 3. In general there
are $\sum_{p<r}(i_p-1)\le U_r$ marked subtrees.

The bound $U_r$ counts \emph{subtrees}, not starts. We must account
for every long job starting in these subtrees, even one that ends
before reaching $I_v$. A single cut at $\alpha-1/2$ would miss
all such jobs with $e'<\alpha$. Instead, we group the jobs by the
subtree in which they start and place a cut just beyond each subtree.

\diagram{\includegraphics[width=.94\linewidth]{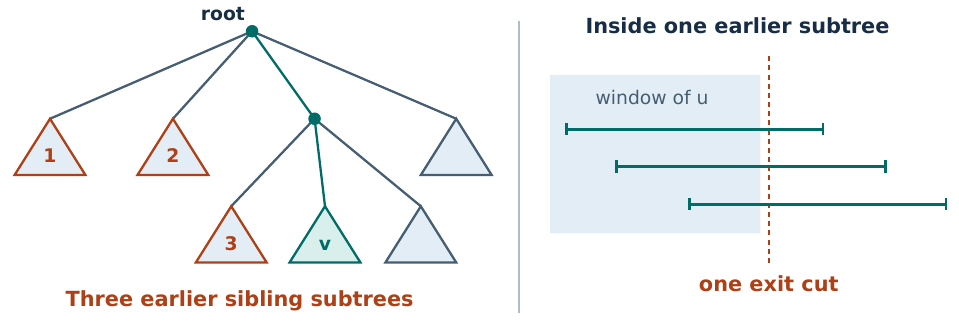}}%
  {frontier}{One cut per marked subtree.}{Left: the three
marked subtrees along the path to $v$ (schematic; not all branches
shown). Right: every long job starting in the shaded window crosses
the same dashed line.}

Fix a marked child $u$ and write $I_u=[a,b]$.
Postorder finishes the entire subtree of $u$ before visiting $v$.
By~\eqref{eq:post}, \emph{one slot of $v$ is longer than the whole
window of $u$}. Thus a long job starting anywhere in $I_u$ satisfies
\[
           e'\ \ge\ s'+\ell'\ \ge\ a+L_v\ >\ a+W_u=b .
\]
Since the endpoints are integers, $s'\le b$ and $e'\ge b+1$.
Thus every job in this group crosses $x_u=b+1/2$. Other jobs may
cross it too, so $P(x_u)$ is an upper bound on the group size.
By~\eqref{eq:cap} this is at most $h-1$. Each job in Case~2 belongs
to exactly one group, giving at most $(h-1)U_r$ jobs in all.

\para{Combining the counts.}
Of the long jobs with $e'\le\beta$, discard those with $s'<\alpha$.
By~\eqref{eq:branch}, the number left inside $I_v$ is at least
\[
 \underbrace{b_r/2-d}_{e'\le\beta}
 -\underbrace{U_r}_{\text{path slots}}
 -\underbrace{(h-1)U_r}_{\text{left subtrees}}
 = b_r/2-d-hU_r\ \ge\ q-d\ \ge\ 1 . \qedhere
\]
\end{proof}

\para{Example.}
Take $h=3$, $(b_0,b_1,b_2)=(2,14,98)$ and let $v$ be the right child
of the root. In a hypothetical perfect matching, at least $14/2=7$
long jobs end by $\beta$. The root itself supplies at most two starts
(Case~1). Its left subtree contains $14+14\cdot98=1386$ original
slots. Their starts form a consecutive block in the sorted list, so
693 survive pairing. Yet at most \emph{two} can be used by long jobs:
a third would violate~\eqref{eq:cap} at the exit cut (Case~2).
Thus at least $7-2-2=3$ long jobs lie in $I_v$. The table in
Section~\ref{sec:leaf} guarantees only one because it uses the bound
$U_1=2$ on the number of left subtrees, whereas here there is just one.

\pg
\subsection{Choosing the common leaf after the matching}\label{sec:leaf}
The local statements do not refer to a particular leaf. Indeed, the
matching need not use any of the original slots as its actual intervals.
We choose the leaf only after all assignments are known.

\begin{proof}[Proof of the lower bound in Theorem~\ref{th:pair}]
Suppose $d\le q-1$. Start with the root. Take the job supplied by
Lemma~\ref{lem:local}. Its actual length $e'-s'$ is at least its assigned
duration, hence at least the slot length. Lemma~\ref{lem:ruler} gives
a whole child window inside that job. Move to that child and repeat.
After $h$ steps we reach a leaf $x$.
\diagram{\includegraphics[width=.94\linewidth]{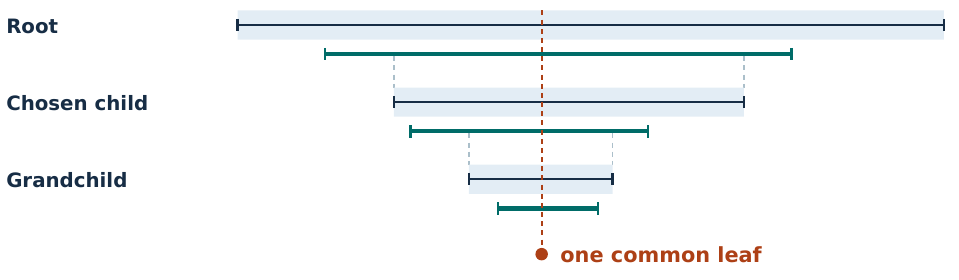}}%
  {descent}{The descent for $h=3$, drawn schematically.}{The
dark bars are windows, the lower bars are reassigned jobs. The next
window lies inside the preceding job. The vertical line passes through
all three jobs.}

The chosen jobs are distinct. A job chosen at $v$ has length at least
$L_v$, whereas the window of any proper descendant has width less
than $L_v$. This job cannot be chosen again below $v$. All $h$ jobs
contain $x$. The leaf is strictly inside the slots on its path and
outside every other slot, so it is not an endpoint. This contradicts
$P(x)\le h-1$ and proves $D\ge q$.
\end{proof}

\para{The first nonzero deficiency.}
For $q=1$ the height is three. Taking equality in~\eqref{eq:branch}
gives $(b_0,b_1,b_2)=(2,14,98)$. Section~\ref{sec:count} derives the
general formula for arbitrary $q$. If a perfect matching existed,
each cut would have capacity two. The localization count would read
\begin{center}
\begin{tabular}{@{}rrrrr@{}}
\toprule
Depth $r$ & $b_r$ & $b_r/2$ & at most $3U_r$ lost left & guaranteed inside\\
\midrule
0 & 2 & 1 & 0 & 1\\
1 & 14 & 7 & 6 & 1\\
2 & 98 & 49 & 48 & 1\\
\bottomrule
\end{tabular}
\end{center}
There are $2+2\cdot14+2\cdot14\cdot98=2774$ slots and $1387$ labels
in each list. The argument excludes every matching of size $1387$.
We next construct one of size $1386$, as part of a general upper bound.

\pg
\subsection{Tightness: which slots should we request?}
The bound $D\ge q$ suffices for a lower bound on the gap. Proving
$D\le q$ as well gives the exact integer optimum in Section~\ref{sec:pack}.

\begin{proof}[Proof of the upper bound in Theorem~\ref{th:pair}]
In each node, number the original slots from left to right, starting
at~1. Select all even-numbered slots. Each selected slot $[S,E]$
defines a \emph{request}: find a job from the merged lists with
$s'\le S$, $\ell'=E-S$ and $e'\ge E$. Thus the job must cover the
entire slot. In Figure~\ref{fig:basic} we select the second slot
of each node (rows 2, 4 and 6 of the original slots on
page~\pageref{sec:lists}).

\begin{center}
\small
\begin{tabular}{@{}lcc@{\hspace{18pt}}ccc@{}}
\toprule
Node & First slot & \textbf{\color{sea}Selected slot} & Start & Duration & End\\
\midrule
Root & $[0,82]$ & $\color{sea}[83,165]$ & $s'\le83$ & $\ell'=82$ & $e'\ge165$\\
$A$ & $[36,41]$ & $\color{sea}[42,47]$ & $s'\le42$ & $\ell'=5$ & $e'\ge47$\\
$B$ & $[84,100]$ & $\color{sea}[101,117]$ & $s'\le101$ & $\ell'=16$ & $e'\ge117$\\
\bottomrule
\end{tabular}
\end{center}
Selecting half the slots at each node gives $k$ requests and uses
each duration with exactly its available multiplicity. We assign
starts and ends independently.

\para{Starts.}
A request with start $S$ can use any retained start $s'\le S$.
Scan the original starts in increasing order. In every prefix we
compare how many requests need a start by this point (demand) with
how many starts pairing has retained so far (supply).

Consider the first $a$ original starts. For each internal node $v$,
let $a_v$ count the starts of its slots in this prefix. These are
the first $a_v$ slots of $v$ from left to right. We selected slots
$2,4,\ldots$ \emph{within each node}, so $v$ contributes exactly
$\fl{a_v/2}$ requests. In contrast, pairing retained starts of ranks
$1,3,\ldots$ in the \emph{global list}, giving $\ce{a/2}$ starts.
Since $\sum_v a_v=a$, rounding down separately gives
\[
  \underbrace{\sum_v\fl{a_v/2}}_{\text{demand}}
  \ \le\ \fl{a/2}\ \le\
  \underbrace{\ce{a/2}}_{\text{supply}} .
\]
Process requests in increasing order of $S$. At the $j$th request,
the prefix ending at its $S$ contains at least $j$ retained starts.
Only $j-1$ have been used. Assign the smallest unused start;
it must satisfy $s'\le S$.

\begin{center}
\small
\begin{tabular}{@{}lrrrrrr@{}}
\toprule
Original start & 0 & 36 & 42 & 83 & 84 & 101\\
\midrule
Request at $S$ & & & $A$ & Root & & $B$\\
Retained start $s'$ & 0 & & 42 & & 84 & \\
\midrule
Demand so far & 0 & 0 & 1 & 2 & 2 & 3\\
Supply so far & 1 & 1 & 2 & 2 & 3 & 3\\
\bottomrule
\end{tabular}
\end{center}
For $a=3$ the prefix is $0,36,42$. It contains one root slot and
two slots of $A$, so only $A$ has a request. Both $0$ and $42$
are available. We give $0$ to $A$. At $S=83$ the root takes $42$,
leaving no unused start in that prefix. Finally $B$ takes $84$.

\pg
\para{Ends.}
A request with end $E$ needs a retained end $e'\ge E$. This time
we scan from right to left: demand and supply must be compared
in every \emph{suffix}. We can count both by subtracting the
corresponding prefix counts from $k$.

For each internal node $v$, let $c_v$ count its slots whose ends
are among the first $c$ in the sorted list of original ends.
As for starts, we selected the even-numbered slots at each node.
Each odd $c_v$ loses half a unit when we round $c_v/2$ down.
If $J$ counts the nodes with $c_v$ odd, the prefix therefore contains
\[
  \sum_v\fl{c_v/2}=\frac{c-J}{2}
\]
requested ends. Pairing retained the ends of even global ranks,
so the same prefix contains $\fl{c/2}$ retained ends.

Since each node has an even number of slots, an odd $c_v$ means
that at least one of its slots ends on each side of the cut.
Its window straddles the cut. At most one window per depth does so,
hence $J\le h$.

In the complementary suffix, the excess of requests over available
ends is exactly
\[
 \underbrace{\left(k-\frac{c-J}{2}\right)}_{\text{demand}}
 -\underbrace{\left(k-\fl{c/2}\right)}_{\text{supply}}
   =\fl{J/2}\le\fl{h/2}=q.
\]
Here $c-J$ is even, so $c$ and $J$ have the same parity.

Discard the $q$ requests with latest ends. In a suffix with $m$ requests
this removes $\min(m,q)$ of them, so \emph{every} suffix now has enough
ends. Process the remaining requests in decreasing order of $E$,
giving each the largest unused end. The start assignments of the
surviving requests remain valid. This gives $k-q$ jobs.
\end{proof}

The bound $D\le q$ uses neither the offset rule nor the branching
condition~\eqref{eq:branch}.

\para{Why the last deletion is safe.}
In the same example, read the last two rows from right to left.
Each column counts the suffix beginning at the indicated end.
\begin{center}
\small
\begin{tabular}{@{}lrrrrrr@{}}
\toprule
Original end & 41 & 47 & 82 & 100 & \textbf{\color{sea}117} & 165\\
\midrule
Request at $E$ & & $A$ & & & $B$ & Root\\
Retained end $e'$ & & 47 & & 100 & & 165\\
\midrule
Demand in suffix & 3 & 3 & 2 & 2 & \textbf{\color{sea}2} & 1\\
Supply in suffix & 3 & 3 & 2 & 2 & \textbf{\color{sea}1} & 1\\
\bottomrule
\end{tabular}
\end{center}
The suffix starting at $117$ has two requests, $B$ and the root,
but just one retained end, $165$. Dropping the root's request
frees $165$ for $B$. Taking the largest unused end at each step
gives $(84,16,165)$ for $B$ and $(0,5,100)$ for $A$. The job
$(0,5,47)$ would also satisfy $A$'s request.

Without the even-slot restriction, rows 2, 3 and 5 after merging
give a perfect matching (Section~\ref{sec:cut}).

\pg
\parttitle{Encoding the lists as items}\label{sec:pack}
We now use the $3k$ labels, not the $2k$ original rows, as items.
From this point on the shape of the tree is immaterial.

\para{The two configuration LPs.}
Label the items even when their sizes $a_i$ coincide. A configuration
is an integer vector $p\ge0$ with $\sum_i a_i p_i\le1$. BP also requires
$p_i\le1$; CS allows repetitions. Each label has unit demand:
\[
  \min\ \sum_p x_p \qquad
  \text{subject to}\qquad \sum_p p_i x_p=1\quad(\text{all }i),
  \qquad x_p\ge0.
\]
Both models have integer optimum $\OPT$: with unit demands, a
configuration that repeats a label cannot have positive integer weight.

Replacing $=1$ by $\ge1$ preserves both the fractional and the integer
optimum. Both families are closed under deletion, so we can remove
excess copies, splitting configuration weights if necessary in the LP.
With $\ge1$ we may keep only \emph{maximal} configurations: adding
items until no more fit never decreases coverage. A maximal
configuration need not fill the bin. With equality we retain all
feasible configurations.

\begin{theorem}[Exact transfer]\label{th:roles}
Suppose three lists of $k$ labels each admit a fractional matching
covering each label exactly once. If their integral deficiency is $D$,
we can construct $3k$ items of sizes arbitrarily close to $1/3$ with
\[
     \LP_{\rm BP}=\LP_{\rm CS}=k,\qquad \OPT=k+\ce{D/8}.
\]
The sizes can be chosen rational even for lists of real numbers.
\end{theorem}

\para{Two scales in one number.}
Denote the three roles by $X,Y,Z$. Take a rational $G$ larger than
three times the maximum absolute list entry. Use sizes
\begin{equation}\label{eq:sizes}
\begin{aligned}
 a(X_{s'})&=1/3+\eta(\phantom{-}4G+s'),\\
 a(Y_{\ell'})&=1/3+\eta(\phantom{-}6G+\ell'),\\
 a(Z_{e'})&=1/3+\eta(-10G-e').
\end{aligned}
\end{equation}
Choose rational $\eta>0$ small enough that all sizes lie in
$(1/4,1/2)$ and in the required neighbourhood of $1/3$.
A bin with one item of each role has load
\[
             1+\eta\big((4+6-10)G+s'+\ell'-e'\big).
\]
Thus an $XYZ$ triple fits exactly when~\eqref{eq:job} holds. The
fractional matching uses only such triples and gives an LP solution
of cost $k$ without repetitions. No solution costs less: even a
configuration with repetitions covers at most three units of demand.

\para{Back to the nine items.}
In the running example use $X_0,X_{42},X_{84}$, $Y_5,Y_{16},Y_{82}$ and
$Z_{47},Z_{100},Z_{165}$. Rows 2, 3 and 5 pack them in three bins. The six
half-weight rows give the same cost fractionally.

\pg
\subsection{How many of the missing triples can be replaced?}
Nothing requires an integral packing to respect the three roles.
For a triple with nonzero sum of role coefficients, that sum determines
feasibility: the three lower-order terms have total magnitude less
than $G$. Here is the full catalogue, including repeated roles.
\begin{center}
\setlength{\tabcolsep}{3.2pt}\begin{tabular}{@{}lrrrrrrrrrr@{}}
\toprule
Roles & $XXX$&$XXY$&$XYY$&$YYY$&$YYZ$&$XYZ$&$XXZ$&$XZZ$&$YZZ$&$ZZZ$\\
Sum &12&14&16&18&2&0&$-2$&$-16$&$-14$&$-30$\\
\bottomrule
\end{tabular}
\end{center}
Only $XYZ$ depends on the lists. Every feasible triple uses a $Z$.

\begin{proof}[Proof of the integer assertion of Theorem~\ref{th:roles}]
Take any packing with $k-r$ triples of type $XYZ$. These triples are
a matching, so $r\ge D$. There remain $r$ items of each role.

\para{First loss: a factor of four.}
Suppose $a$ further triples are $XXZ$. Then $2a\le r$. Each other
triple uses at least two of the remaining $r-a$ items of role $Z$.
Thus the number of further triples is at most
\[
           a+\fl{(r-a)/2}\ \le\ \fl{3r/4}.
\]
Equality is possible: take $a=\fl{r/2}$ copies of $XXZ$ followed by
$\fl{(r-a)/2}$ copies of $YZZ$. All these choices fit regardless of
the labels. Starting from a maximum $XYZ$ matching therefore gives
the maximum number of disjoint feasible triples
\[
                     M_3=k-D+\fl{3D/4}=k-\ce{D/4}.
\]

\para{Second loss: a factor of two.}
With $u$ triples one needs $u+\ce{(3k-3u)/2}$ bins, counting the rest
in pairs and possibly a singleton. This is feasible because every
pair fits, and is nonincreasing in $u$. Put $u=M_3$ to obtain
\[
   \OPT=\ce{(3k-M_3)/2}=k+\ce{\ce{D/4}/2}=k+\ce{D/8}.\qedhere
\]
\end{proof}

\para{Example: $D=8$.}
The eight unused items of each role give four $XXZ$ and two $YZZ$
triples. The six remaining $Y$ items fill three pairs. This costs
nine bins in place of eight. At $D=9$ the gap becomes two.

\para{Rational sizes for real lists.}
For rational entries, \eqref{eq:sizes} already gives rational sizes.
For real entries, choose $R>0$ so large that $R(s'+\ell'-e')>2$
for each of the finitely many triples violating~\eqref{eq:job}.
Replace the entries by
\[
  \fl{Rs'},\qquad \fl{R\ell'},\qquad \fl{Re'} .
\]
Every legal triple stays legal since $\fl{x}+\fl{y}\le\fl{x+y}$.
For a forbidden triple the left side loses less than two units, so
it still exceeds the right side. Thus the same fractional weights
work and $D$ is unchanged. Apply~\eqref{eq:sizes} to the integer lists.

\pg
\parttitle{Counting the items}\label{sec:count}
In the pair construction $h=2q+1$ and $\gap=\ce{q/8}$. To express
the gap in terms of $n$ we need to count the slots, not the numerical
width of the root.

\para{Choosing the branching.}
Take equality in~\eqref{eq:branch}. The initial value is $b_0=2q$.
Subtracting the equality at depth $r$ from the one at depth $r+1$
gives $b_{r+1}-b_r=2hb_r$. Hence
\[
           b_r=AB^r,\qquad A=2q=h-1,\qquad B=1+2h .
\]
These integers are even. For example $q=2$ gives $h=5$ and
$(4,44,484,5324,58564)$. Here even one missing triple would leave
the overlap bound at four instead of the required five.

\para{The number of slots.}
Each slot creates one child. Thus the slot count at a depth is the
product of the branching numbers through that depth.
\begin{center}
\begin{tabular}{@{}rrrr@{}}
\toprule
Depth & Nodes & Slots per node & Slots at that depth\\
\midrule
$0$ & $1$ & $A$ & $A$\\
$1$ & $A$ & $AB$ & $A^2B$\\
$2$ & $A^2B$ & $AB^2$ & $A^3B^3$\\
$3$ & $A^3B^3$ & $AB^3$ & $A^4B^6$\\
$i-1$ & $A^{i-1}B^{(i-1)(i-2)/2}$ & $AB^{i-1}$ & $A^iB^{i(i-1)/2}$\\
\bottomrule
\end{tabular}
\end{center}
Write $N$ for the number of slots. Each of the three lists has $N/2$
labels. Consequently
\begin{equation}\label{eq:N}
        n=\frac32N,\qquad N=\sum_{i=1}^{h} A^i B^{i(i-1)/2}.
\end{equation}
The exponent $h(h-1)/2$ on the last level is the sum
$0+1+\cdots+(h-1)$. This is where the square root in the result comes
from. Since $N$ is between its last summand and $h$ times that summand,
\begin{equation}\label{eq:asymp}
 \log n=h\log A+\frac{h(h-1)}2\log B+O(\log h)
          =\left(\frac12+o(1)\right)h^2\log h .
\end{equation}
The extra factor $\log h$ comes from the growth of $B$ with $h$.

\pg
\subsection{Inverting the count}
Taking a second logarithm in~\eqref{eq:asymp} gives
\[
 \log\log n=2\log h+\log\log h-\log 2+o(1)
           =(2+o(1))\log h .
\]
Dividing cancels the factor $\log h$:
\begin{equation}\label{eq:inversion}
  F(n):=\sqrt{\frac{\log n}{\log\log n}}
   =\sqrt{\frac{(1/2+o(1))h^2\log h}{(2+o(1))\log h}}
   =\left(\frac12+o(1)\right)h .
\end{equation}
Since $D=q=(h-1)/2$, Theorem~\ref{th:roles} gives the following
bound without any change in the fractional weights.

\begin{prop}[Half-integral family]\label{prop:half}
For each integer $q\ge1$, let $n_q=3k$ be the item count in~\eqref{eq:N}.
Assigning weight $1/2$ to each of the $2k$ rows gives an optimal
solution of value $k$ for both configuration LPs. Moreover,
\[
 \gap_{\rm BP}=\gap_{\rm CS}=\ce{q/8}
           =\left(\frac18+o(1)\right)F(n_q)\qquad(q\to\infty).
\]
\end{prop}

\para{Examples.}
The first few choices show two separate sources of growth: it takes
eight additional units of list deficiency to force another bin, and
two more levels to force each additional unit of deficiency.
\begin{center}
\begin{tabular}{@{}rrrrrl@{}}
\toprule
$q$ & $h$ & $b_0$ & $b_{r+1}/b_r$ & Gap & Items $n$\\
\midrule
1 & 3 & 2 & 7 & 1 & $4\,161$\\
2 & 5 & 4 & 11 & 1 & $39\,840\,564\,594\,606$\\
8 & 17 & 16 & 35 & 1 & $\approx 4.36\cdot10^{230}$\\
9 & 19 & 18 & 39 & 2 & $\approx 1.25\cdot10^{296}$\\
\bottomrule
\end{tabular}
\end{center}
These counts refer to the displayed construction, not to the
smallest possible instances with those gaps. In particular, the
first three rows are examples of a matching deficiency, not violations
of MIRUP.

\para{Where improvement is possible.}
The factor $1/8$ in Theorem~\ref{th:roles} is exact for this encoding.
At a fixed height, the bound $D\le\fl{h/2}$ is also exact for pairs.
To increase the leading coefficient without changing the order of the
tree size, we will change the relation between $D$ and $h$.

\pg
\parttitle{Grouping by \texorpdfstring{$t$}{t} ranks}\label{sec:general}
We keep the same inequality $s'+\ell'\le e'$ and the same three roles.
The parameter $t$ controls the number of occurrences of each label
in a fractional plan. It does not change the bin cardinality.

\begin{theorem}[Grouping theorem]\label{th:group}
Fix integers $t\ge2$ and $j\ge1$. Set
\[
            h=jt+1,\qquad q=j(t-1),\qquad U_r=\sum_{p<r}b_p .
\]
Choose positive multiples $b_r$ of $t$ such that
\begin{equation}\label{eq:tgrowth}
            b_r/t\ge q+hU_r \qquad(0\le r<h).
\end{equation}
From $tk$ slots we obtain three lists of $k$ labels with a fractional
perfect matching of row weights $1/t$ and deficiency exactly $q$.
\end{theorem}

\begin{proof}
Sort the three columns of the original slots as before. In each
successive block of $t$ ranks, keep the first start, the first duration
and the last end, each in its own list. Replace all $t$ occurrences
by the selected label. Each original row stays legal. Since $t\mid b_r$,
the duration $L_v$ occurs on exactly $b_r/t$ physical labels.
The $tk$ original rows with weight $1/t$ cover each label exactly once.

\para{A. Overlap.}
Fix any matching of size $k-d$. At a cut with $a$ original starts
and $c$ original ends to the left we have $a-c\le h$ and
\[
 P(x)\le\ce{a/t}-\fl{c/t}+d
       \le\ce{(h+t-1)/t}+d=j+1+d .
\]
Indeed, writing $c=mt+u$ with $0\le u<t$ bounds the difference
of the rounded terms by $\ce{(h+u)/t}$. If $d\le q-1$, the bound
on $P(x)$ becomes $j+q=h-1$.

\para{B. Localization.}
At a node $v$ of depth $r$ the number of long duration labels is
$(b_r+T)/t$, where $T$ again counts slots after $v$ in postorder.
The last $T$ end ranks contain $T/t$ physical labels, as $t\mid T$.
Thus at least $b_r/t-d$ long jobs end no later than the right edge
of $I_v$. The earlier sibling subtrees still contribute at most
$(h-1)U_r$ starts of long jobs, and the ancestors at most $U_r$.
This leaves at least
\[
                 b_r/t-d-hU_r\ge q-d\ge1
\]
inside the window. The descent of Section~\ref{sec:leaf} and
Figure~\ref{fig:descent} now forces $h$ jobs through a leaf,
a contradiction. Hence $D\ge q$.

\pg
\para{Tightness.}
Request slots $t,2t,\ldots,b_r$ separately in each node.
There are $k$ requests, with exactly the available durations.
In a prefix of $a$ original starts the number of requests is
$\sum_v\fl{a_v/t}\le\ce{a/t}$. For a prefix of $c$ original ends, put
$J=\sum_v(c_v\bmod t)$. Again only windows on a single path contribute,
so $J\le h(t-1)$. The shortage of ends in the complementary suffix is
\[
 \fl{c/t}-\frac{c-J}{t}=\fl{J/t}
    \le\fl{h(t-1)/t}=j(t-1)=q.
\]
Delete the $q$ latest requests by end and assign the remaining starts
and ends by rank. This proves $D\le q$.
\end{proof}

\subsection{The gain and the price of grouping}\label{sec:gain}
The list deficiency is now $(h-1)(1-1/t)$. At a fixed height this
can be almost twice as large as before. For instance:
\begin{center}
\begin{tabular}{@{}rrrrr@{}}
\toprule
$h$ & $t$ & $j$ & Cut bound for $d=0$ & $D$\\
\midrule
13&2&6&7&6\\
13&3&4&5&8\\
13&4&3&4&9\\
13&6&2&3&10\\
13&12&1&2&11\\
\bottomrule
\end{tabular}
\end{center}
The cut column is the upper bound a hypothetical perfect matching
would have to satisfy. Each row uses its own branching numbers.
Taking equality in~\eqref{eq:tgrowth} gives
\begin{equation}\label{eq:tcount}
 b_r=AB^r,\quad A=tq,\quad B=1+th,\qquad
 n=\frac3t\sum_{i=1}^{h} A^i B^{i(i-1)/2}.
\end{equation}
The new price is in the base $1+th$. Taking $t=h-1$ would make
$\log B\sim2\log h$ instead of $\log h$. We want $t$ to tend to
infinity but $\log t$ to be negligible compared to $\log h$.

\para{A concrete gap of two.}
Take $t=10$, $j=1$, hence $h=11$ and $q=9$.
Then $b_r=90\cdot111^r$ and~\eqref{eq:tcount} gives
$n\approx2.93\cdot10^{133}$ instead of $1.25\cdot10^{296}$ for
$t=2$ and $q=9$. Both have $\OPT=\LP+2$ with integral $\LP$.
This comparison uses the same deficiency, not the same height.

\pg
\subsection{The coefficient and the prescribed number of items}\label{sec:coefficient}

\begin{proof}[Proof of Theorem~\ref{th:main}]
Let $j$ tend to infinity through positive integers and use
\[
 t=\max\{2,\ce{\log j}\},\qquad h=jt+1,\qquad q=j(t-1).
\]
Write $n_j$ for the value in~\eqref{eq:tcount}. Then $\log t=o(\log h)$,
$\log A=O(\log h)$ and $\log B\sim\log h$. As in~\eqref{eq:asymp},
the largest summand determines the leading term:
\[
 \log n_j=h\log A+\frac{h(h-1)}2\log B+\log(3/t)+O(\log h)
          =\left(\frac12+o(1)\right)h^2\log h .
\]
Thus $F(n_j)\sim h/2$ by~\eqref{eq:inversion}, just as for pairs.
This time $q/h\to1$, rather than $1/2$. By Theorems~\ref{th:group}
and~\ref{th:roles},
\[
        \frac{\gap}{F(n_j)}
        =\frac{\ce{q/8}}{F(n_j)}
        \longrightarrow \frac{1/8}{1/2}=\frac14 .
\]

\para{Every sufficiently large multiple of three.}
Given $3m$, take the largest $j$ with $n_j=3k\le3m$.
Since consecutive heights have ratio tending to one, so do
$\log n_{j+1}$ and $\log n_j$. Hence $F(3m)\sim F(n_j)$.
To get exactly $m$ labels per role, choose an integer $H$ greater
than every old entry. Append $m-k$ new rows $(H,H,2H)$ on fresh
labels, each with weight one. An old end cannot be matched with a
new start or duration, by nonnegativity. Thus at most $k-D$ jobs
can use old ends, and at most $m-k$ more can use new ends. Both
bounds are attained simultaneously, so $D$ is unchanged. Apply
the numerical encoding only after this extension.

\para{The other two residues.}
Write $n=3m+r$ with $r=4$ or $5$. Append $r$ items of size $1/3$ to
the instance on $3m$ items. Number the new items modulo $r$ and use
each triple $(i,i+1,i+2)$ with weight $1/3$. Each new item occurs in
three triples, and no triple repeats an item. This gives a BP solution
of cost $m+r/3=n/3$, optimal even in CS since no four items fit.

Let $g$ be the gap on the old items. Deleting the new items from
\emph{any} packing leaves a packing of the old ones, even if the two
sets were mixed. Conversely, the new items alone fit in two bins. Thus
\[
   m+g\le\OPT\le m+g+2,\qquad
   g-r/3\le\OPT-n/3\le g+2-r/3 .
\]
The change is bounded, and $F(n)\sim F(3m)$.

\para{Distinct rational sizes.}
Use rational choices throughout and choose a common denominator $H_0$
divisible by 12. Each size lies at least $1/H_0$ above $1/4$. Decrease
the $i$th size by $i/(10nH_0)$. Ties are broken, and different
original values were at least $1/H_0$ apart. Any forbidden triple
previously exceeded one by at least $1/H_0$, whereas its decrease is
at most $3/(10H_0)$, including repeated labels. Every pair still fits
and four items still do not. This preserves both configuration families
exactly and completes the proof.
\end{proof}

\pg
\subsection{Prescribing the integer optimum}\label{sec:interpolate}

\para{Interpolation.}
For $3\nmid n$ the preceding proof bounds the gap to within a constant.
We can also prescribe the exact integer optimum.
Suppose an instance with rational sizes in $(1/4,1/2)$ has a fractional
BP cover of cost $n/3$ and integer optimum $P$. For every integer
\[
                    \ce{n/3}\le b\le P
\]
there is an instance on the same items with both LP values still
$n/3$ and integer optimum exactly $b$.

Indeed, first reduce all sizes to a common rational number strictly
between $1/4$ and the smaller of $1/3$ and the minimum original size.
Now every triple fits. Restore the original sizes one item at a time.
The optimum starts at $\ce{n/3}$ and cannot decrease. It increases by
at most one at each step: the restored item can always be moved to
a bin of its own. Stop when the optimum reaches $b$. The original
fractional cover is feasible throughout, and the cardinality bound
still applies. Finally, break ties as above.

\para{The target optimum.}
Write $n=3m+r$ with $r\in\{3,4,5\}$, reserving three items even when
$3\mid n$. Cover the $r$ items by cyclic triples; for $r=3$ this is
just one triple of weight one. Let $P$ be the optimum after adding
these items. If the three lists of length $m$ have deficiency at
least $q\ge16$, the old items alone require at least $m+\ce{q/8}$
bins by Theorem~\ref{th:roles}. Hence
\[
        \ce{n/3}\le m+2\le
        \underbrace{m+\fl{q/8}}_{b}
        \le m+\ce{q/8}\le P .
\]
Interpolation realizes $b$ exactly. We only need $D\ge q$ here;
the original trees require $D=q$ for their exact gap formulas.

\para{Choosing the tree directly from $n$.}
Here is the choice used in Lean. Keep $m=\fl{(n-3)/3}$ and put
\[
 t=\fl{\frac{(\log\log n)^{1/4}}{\sqrt{10}}},\qquad
 j=\fl{\frac{2F(n)-3}{t}},\qquad h=jt+1,\qquad q=j(t-1).
\]
For large $n$, $t\ge2$ and $q\sim 2F(n)$. Let $S$ be the number of
slots in~\eqref{eq:tcount}. To see that $S\le mt$, note that
$A<B$ and $b_r+1\le B^{r+1}$. Expanding the product gives
\[
 S+1\le\prod_{r=0}^{h-1}(b_r+1)\le B^{h(h+1)/2}.
\]
We have $h+2\le2F(n)$ and $B=1+th\le 2tF(n)\le\sqrt{\log n}$.
Thus for large $n$, using $h(h+1)/2+1\le 2F(n)^2$,
\[
 6(S+1)\le B^{h(h+1)/2+1}\le(\log n)^{F(n)^2}=n.
\]
We can therefore add $mt-S$ disjoint slots to the right of the tree
before grouping. Give them length greater than the root width. They
come last in all three orders and form whole groups of $t$.
No new start or duration can use an old end, so $D\ge q$ still holds.

\pg
\subsection{How many bits describe the instance?}\label{sec:bits}

For the construction of Section~\ref{sec:interpolate}, we can store
the entire instance in $(n+1)(3n+8)$ bits, before any optional
contraction towards $1/3$. The large coordinates in the tree are the
only potential obstacle. We bound their bit lengths by charging each
node to the groups of slots it contributes.

\para{The cost of one node.}
Let $M$ and $M'$ be the running maxima just before and just after
processing a node with $b$ slots in postorder. Its immediate children
have widths $w_i\le M$. From~\eqref{eq:L},
\[
 M'+2\le b(b+1)(M+2)+1\le (b+1)^2(M+2).
\]
Write $b=td$. Since $d\ge q=j(t-1)\ge t-1$, we have
$b+1\le(d+1)^2$ and $d+1\le 2^d$. Thus $(b+1)^2\le 2^{4d}$:
the node adds at most four bits per group of $t$ slots.

\para{From the root to the three lists.}
Initially $M+2=2$. Multiplying over all internal nodes and using
$\sum_v b(v)=S\le mt$ gives root width $W$ with
$W+2\le 2^{1+4S/t}\le 2^{4m+1}$. Place the first extra slot at $W+1$,
use length $W+1$ and leave unit gaps. The root alone has $tq$ slots,
so $tq\le S\le mt$ and $t\le q+1\le m+1$. Thus every coordinate,
even after padding, is at most
\[
 (mt+1)(W+2)\le (m+1)^2\,2^{4m+1}\le 2^{6m+1}.
\]
Grouping only selects existing coordinates.

\para{A common denominator.}
In~\eqref{eq:sizes} take $G=2^{6m+3}$ and $\eta=1/(144G)$.
Then $G$ exceeds three times every list entry. With denominator
$144G$, the extra items of size $1/3$ have numerator $48G$.
Interpolation may start with every numerator equal to $36G+1$:
no original numerator is smaller, and every triple fits.

To break ties, multiply all numerators and the denominator by
$4(n+1)$, then subtract $i$ from numerator $i$, for $0\le i<n$.
A forbidden triple exceeded the old capacity by at least one unit.
After scaling, its excess is at least $4(n+1)$ and the subtractions
cost at most $3(n-1)$, even with repetitions. Each numerator was
at least one unit above a quarter of the capacity, so each size stays
above $1/4$. The new numerators are distinct modulo $4(n+1)$.
The resulting denominator satisfies
\[
 C=4(n+1)\cdot144\cdot 2^{6m+3}<2^{3n+7},
\]
since $n+1\le2^n$, $144<2^8$ and $3m\le n-3$.
Write $n$ ones and a zero, followed by $C$ and the $n$ numerators
in binary, each in $3n+7$ bits. This gives the stated length,
at most $8n^2$ for $n\ge3$.
\para{The remaining question.}
The present lower bound is still $o(\log n)$. The factor $h$ in
\eqref{eq:tgrowth} arises because each earlier sibling subtree is
charged separately for up to $h-1$ jobs. The proof does not decide
whether there is a construction with substantially smaller branching,
or a general sublogarithmic upper bound.

\pg
\markright{The exact-volume case}
\parttitle{The exact-volume case}\label{sec:volume}

In both BP and CS, setting each dual price $y_i$ equal to the item
size $a_i$ is always feasible: every configuration $p$ satisfies
$\sum_i p_i y_i=\sum_i p_i a_i\le1$. Since each item has unit demand,
these prices have dual value $\sum_i a_i$. Thus \emph{exact volume},
$\LP=\sum_i a_i$, means precisely that $y_i=a_i$ is dual optimal.

Both optimization problems remain as in Section~\ref{sec:pack}.
By complementary slackness, at exact volume every configuration of
positive weight in an optimal fractional solution must be full.
Conversely, a fractional solution using only full configurations
attains the volume bound. The integer packing may still use
configurations with $\sum_i p_i a_i<1$.

By~\eqref{eq:sizes}, a row $(s,\ell,e)$ leaves $\eta(e-s-\ell)$
units of space in its bin. We will replace each fractional row by
several tight rows \emph{before} encoding the lists as items.

\begin{corollary}[Exact volume]\label{cor:volume}
For every sufficiently large multiple $n$ of three there is an
instance with $n$ rational item sizes in $(1/4,1/2)$, arbitrarily
close to $1/3$, such that
\[
  \sum_{i=1}^{n}a_i=\LP_{\rm BP}=\LP_{\rm CS}=\frac n3,\qquad
  \gap_{\rm BP}=\gap_{\rm CS}\ge
     \left(\frac18-o(1)\right)F(n).
\]
Here $F(n)=\sqrt{\log n/\log\log n}$. Sizes may repeat.
\end{corollary}

We combine the private tokens of Mehta~\cite{Mehta} with the
state paths of Doron-Arad~\cite[Section 2.1]{DA}; see also
\cite[Proposition 9.1]{YTS}. A single new duration label (a \emph{token})
can serve all $t$ short steps of a path: each step has weight $1/t$.

\begin{lemma}[Completing the lists]\label{lem:completion}
Let $t\ge2$ be an integer. Consider three lists, each of length $k$,
with nonnegative rational entries and deficiency $D$. Suppose $kt$
legal rows cover each label exactly $t$ times. For every integer
\[
                         M\ge k(1+t^2)
\]
there are three lists of length $M$ with nonnegative rational entries,
deficiency $D'\ge D/2$ and a perfect fractional matching using only
rows with $s+\ell=e$.
\end{lemma}

\begin{proof}[Proof of Corollary~\ref{cor:volume} assuming the lemma]
Use the family of Section~\ref{sec:coefficient} with $n_j=3k_j$
items and group size $t_j=\max\{2,\ce{\log j}\}$. Put
\[
                N_j=n_j(1+t_j^2).
\]
Given $n=3M$, take the largest $j$ with $N_j\le n$. The extra factor
costs only $O(\log t_j)$ in $\log N_j$. Thus
$\log n_j\le\log n<\log N_{j+1}\sim\log n_j$, so $F(n)\sim F(n_j)$.
The original deficiency is $q_j=j(t_j-1)\sim 2F(n_j)$.

Apply the lemma and then Theorem~\ref{th:roles}. By~\eqref{eq:sizes},
every triple in the fractional plan has size exactly one. Summing
with the plan weights gives total size $M$, since each item has
coverage one. Both LP values are $M$, and
\[
   \gap_{\rm BP}=\gap_{\rm CS}=\ce{D'/8}\ge q_j/16
          \sim F(n)/8 .\qedhere
\]
\end{proof}

\para{An exact-volume gap of at least two.}
Take $j=1$ and $t=18$ in Theorem~\ref{th:group}. Then $h=19$,
$q=17$ and $D'\ge9$. With $A=306$, $B=343$ in~\eqref{eq:tcount},
completion multiplies the item count by $325$, giving approximately
$3.15\cdot10^{482}$ items.

\pg
\subsection{One token per fractional row}
\begin{proof}[Proof of Lemma~\ref{lem:completion}]
Choose an integer $H$ larger than every entry. Keep the original
starts and add $4H$ to every original duration and end. This leaves
all slacks unchanged. In any matching, a shifted duration can then use
only an original start.

\para{An example with $t=2$.}
Let $H=10$. The row $(1,3,8)$ of weight $1/2$ becomes $(1,43,48)$.
Moving the end to $44$ could invalidate the other row using that
label. Instead we keep $48$ and fill the slack of four in two equal steps.

\diagram{\includegraphics[width=.97\linewidth]{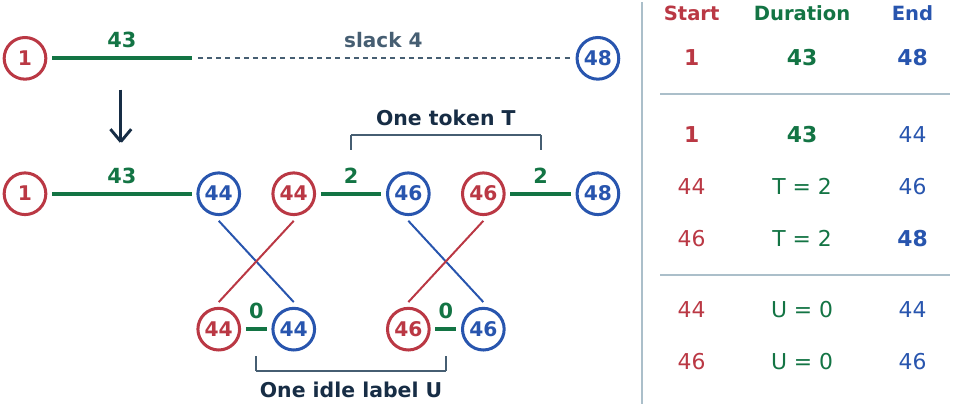}}%
  {completion}{Five tight rows of weight $1/2$.}{Crossed
lines link two uses of a start or end. Each bracket links two uses of
one duration. Lengths are not to scale.}

The original labels (bold) keep coverage $1/2$. The two short steps
fully cover $T$. BP allows this because they use $T$ in different triples.

At $44$ the end of one step and the start of the next are distinct
labels. The loop $(44,U,44)$ supplies the missing half of each.
Together the loops at $44$ and $46$ cover $U$ fully. Its duration
is zero, but its item size in~\eqref{eq:sizes} is near $1/3$.

\para{General $t$.}
For each of the $kt$ row occurrences $(s,\ell,e)$ set
\[
  \tau=(e-s-\ell)/t,\qquad
  w_i=4H+s+\ell+i\tau\quad(0\le i\le t).
\]
\noindent\begin{minipage}[c]{.55\linewidth}
Give each state $w_0,\ldots,w_{t-1}$ a new start and a new end.
The last point $w_t=4H+e$ is the shifted original end. Add one
token $T$ of duration $\tau$ and $t-1$ idle labels $U_1,\ldots,U_{t-1}$
of duration zero. Only the new labels are private to this occurrence.
\end{minipage}\hfill
\begin{minipage}[c]{.415\linewidth}
\includegraphics[width=\linewidth]{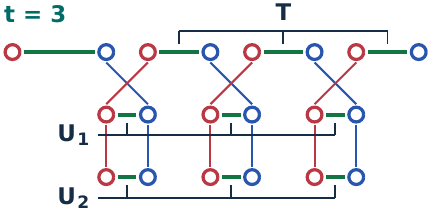}
\end{minipage}\par\smallskip

Use $4H+\ell$ from $s$ to $w_0$, the same $T$ on all $t$ subsequent
steps, and each $U_j$ in one loop at every state. Give every row
weight $1/t$. All rows are tight. Each new duration occurs $t$ times;
each state label occurs once on the path and $t-1$ times in loops.
Even for $\tau=0$, labels with equal coordinates remain distinct.
Each original label still occurs $t$ times across the plan.

Each list gains $t$ labels per occurrence, for a total of
$k+kt\cdot t=k(1+t^2)$. To reach $M$, append fresh rows $(2H,0,2H)$
of weight one. It remains to prove $D'\ge D/2$. We give two proofs:
one follows paths, the other counts ends above each threshold.

\pg
\subsection{First proof of the deficiency bound: paths}\label{sec:paths}
Take a maximum matching of size $M-d$ in the enlarged lists. It may
mix labels from different paths and use any rows with $s+\ell\le e$,
including strict inequalities. We will recover at least $k-2d$ original
jobs without assuming that any path was preserved.

\para{Which jobs must start on the left?}
Call the $k$ shifted original durations \emph{long}. Every long
duration is at least $4H$, whereas all ends are less than $5H$.
If a matched long duration starts at $x$ and ends at $z$, then
$x+4H\le z<5H$. Thus $x<H$, so the start is original: padding
starts are at $2H$ and intermediate starts are at least $4H$.
Since $z\ge4H$, the end is either a shifted original end or the end
of an intermediate state.

\diagram{\includegraphics[width=.99\linewidth]{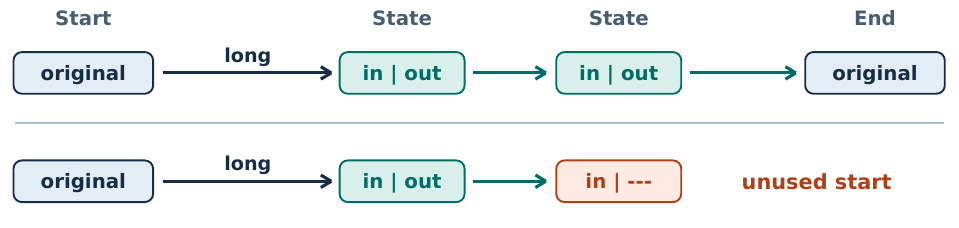}}%
  {decode}{Two possible paths after reassignment.}{Each
intermediate state joins one end label to its paired start label.
The upper path recovers an original job. The lower one stops at an
unused start. Neither path has to follow a fractional row.}

\para{Following a job.}
Make a vertex for each intermediate state, identifying only its two
labels, never different states of equal value. Other starts are sources
and other ends are sinks. Draw each matched job as an edge from its
start to its end. Every vertex has indegree and outdegree at most one.
Consequently an edge leaving a source begins a path: it cannot enter
a cycle, and paths from different sources cannot meet.

Follow the path beginning with each matched long duration.
As all durations are nonnegative, the coordinates never decrease.
After the first edge they are at least $4H$, so the path cannot
reach a padding end or use a second long duration. It ends in one
of two ways:
\begin{itemize}\setlength{\itemsep}{2pt}\setlength{\topsep}{3pt}
\item At a shifted original end $4H+e$. If the first edge used
start $s$ and duration $4H+\ell$, monotonicity gives
\[
                s+4H+\ell\le 4H+e,\qquad s+\ell\le e .
\]
This recovers a legal original job.
\item At an intermediate state whose start is unused. Charge the
path to this start. Different paths charge different labels.
\end{itemize}

\para{Two losses.}
Exactly $d$ labels in each list are unused. At most $d$ of the $k$
long durations are unused, and at most $d$ paths stop at unused
starts. The successful paths have distinct original starts, durations
and ends. Hence $k-D\ge k-2d$, or $D'=d\ge D/2$.
\end{proof}

\pg
\subsection{Second proof of the deficiency bound: thresholds}\label{sec:thresholds}

We give an alternative to Section~\ref{sec:paths}. The construction and
fractional plan are unchanged. Instead of asking which end a path
reaches, we count how many ends remain available beyond each threshold.
This is the proof used in Lean.

\begin{proof}[Second proof of $D'\ge D/2$ in Lemma~\ref{lem:completion}]
Take any matching of size $M-d$. At most $d$ long durations are
unused. Each matched long duration $4H+\ell$ must use an original
start $s$: otherwise its start is at least $2H$ and its end would
exceed $5H$. Keep these start--duration pairs but forget their ends.
Each pair requests an original end of value at least $s+\ell$.
There are $p\ge k-d$ requests, with no start or duration label reused.

\para{How many ends can the requests need?}
Fix $u\ge0$. Count occurrences, including ties, and put
\[
 \begin{aligned}
 R(u)&=\#\{\text{requests with }s+\ell\ge u\},\\
 E(u)&=\#\{\text{original ends with }e\ge u\}.
 \end{aligned}
\]
In the enlarged lists the corresponding threshold is $4H+u$.
Every auxiliary start has a paired auxiliary end at the same
coordinate, including the padding at $2H$. Let $A(u)$ be the number
of such pairs at or above $4H+u$.

There are exactly $E(u)+A(u)$ ends at or above this threshold.
The $R(u)$ long jobs each use one. At least $A(u)-d$ of the high
auxiliary starts are matched, since only $d$ starts are unused in
total. Their jobs also need high ends: all durations are nonnegative.
These two groups of jobs are disjoint, since the long jobs start
on original labels. Consequently
\[
 R(u)+A(u)-d\le E(u)+A(u),\qquad R(u)\le E(u)+d .
\]

\para{The same deletions work at every threshold.}
Discard the $d$ largest requests, or all of them if $p<d$.
At every $u$ the number still requesting an end of value at least $u$
is $\max\{R(u)-d,0\}\le E(u)$. Sort the remaining requests and all
original ends in decreasing order. If the $i$th request has value $u$,
at least $i$ requests have value at least $u$, so at least $i$ ends do
as well. The $i$th end therefore suffices.

This constructs an original matching of size at least
$p-d\ge k-2d$. Taking $d=D'$ gives $D\le2D'$.
\end{proof}

\para{Why the losses do not add up.}
For the rank step alone, take $d=1$, requests $9,9,7,5,4$ and ends
$10,8,6,4,3,2$. At each of $u=9,7,5$ we have $R(u)=E(u)+1$.
Deleting just one of the two requests of value $9$ gives
\[
\begin{array}{l@{\qquad}rrrrrr}
 \text{Remaining requests} & 9&7&5&4&&\\
 \text{Available ends} & 10&8&6&4&3&2
\end{array}
\]
Every occupied column now has its request no larger than its end.
\pg
\markright{Skiving stock}
\parttitle{Skiving stock}\label{sec:skiving}

In skiving stock (bin covering) we maximize the number of disjoint
groups of total size at least one each. Items may be left unused.
The pattern LP maximizes the total weight of such groups subject to
unit availability of each item. A proper pattern uses each label at
most once; the ordinary LP also allows repetitions within a pattern.
Here $\gap_{\rm SS}=\LP-\OPT$, without rounding.

\begin{corollary}[Skiving stock]\label{cor:skiving}
For every sufficiently large $n$ there are $n$ distinct rational
sizes arbitrarily close to $1/3$ for which both pattern LPs have
value $n/3$ and
\[
            \gap_{\rm SS}=\left(\frac18+o(1)\right)F(n).
\]
For all sufficiently large $n$ divisible by three, allowing equal
sizes, we can also achieve exact volume:
\[
 \sum_{i=1}^n b_i=\LP_{\rm proper}=\LP_{\rm ordinary}=\frac n3,\qquad
 \gap_{\rm SS}\ge\left(\frac1{16}-o(1)\right)F(n).
\]
\end{corollary}

\begin{proof}
Specialize Winnington's complement transfer~\cite{Win} to triples.
For a packing instance with $1/4<a_i<1/2$ and $\LP_{\rm BP}=n/3$, put
\[
 b_i=\frac{1-a_i}{2},\qquad
 b_i+b_j+b_k\ge1\quad\Longleftrightarrow\quad a_i+a_j+a_k\le1 .
\]
Since $1/4<b_i<3/8$, no pair covers a bin and every four items do.
An optimal fractional BP solution covers each item exactly once.
It uses only triples, since the total incidence $n$ equals the
upper bound $3(n/3)$. The same triples with the same weights are therefore
feasible in the proper skiving LP. Even the ordinary LP cannot
exceed $n/3$, since every pattern consumes at least three items.

Let $\nu$ be the maximum number of disjoint triples common to the
two problems. The integer packing and covering optima are
\[
 P=\nu+\ce{\frac{n-3\nu}{2}},\qquad
 C=\nu+\fl{\frac{n-3\nu}{4}} .
\]
With $u$ triples, each other packed bin holds at most two items,
while each other covered bin needs at least four. The resulting bounds
improve monotonically with $u$ and are attained at $\nu$ using pairs
or fours. Thus $P=\ce{(n-\nu)/2}$ and $C=\fl{(n+\nu)/4}$.
Eliminating $\nu$ gives
\[
       C=\fl{\frac{n-P}{2}},\qquad
       \gap_{\rm SS}=\frac12\gap_{\rm BP}
              +\frac{(n-P)\bmod 2}{2}.
\]
Apply Theorem~\ref{th:main} and Corollary~\ref{cor:volume}. Reflection
preserves distinctness, halves distances to $1/3$ and preserves exact
volume since $\sum_i b_i=(n-\sum_i a_i)/2$.
\end{proof}

\para{Exact rounding for the three lists.}
In Theorem~\ref{th:roles}, $n=3k$ and $P=k+\ce{D/8}$. Hence
$C=k-\ce{D/16}$ and $\gap_{\rm SS}=\ce{D/16}$.

\pg
\markright{Formal verification}
\section*{Formal verification in Lean 4}
\phantomsection\label{sec:lean}
\addcontentsline{toc}{section}{Formal verification in Lean 4}
The code is available at
\href{https://github.com/aripatti/slot-trees}{\texttt{github.com/aripatti/slot-trees}}
and on \mbox{Zenodo~\cite{LeanArchive}}.
The project uses Lean~4.34.1 and mathlib v4.34.1.
See \texttt{SlotTree.main} for Theorem~\ref{th:main} and \texttt{Verify.lean}
for explicit statements of both pattern LPs.

\para{The optimization problems.}
Lean represents sizes as $w_i/C$ with positive integers $w_i,C$ and
\mbox{$1/4<w_i/C<1/2$}. Packing assigns every item to a bin without
role restrictions. The LP uses real variables and exact unit demands.
\texttt{ExactCover.lean}
proves the equivalences in Section~\ref{sec:pack}, including the use of
maximal patterns with demand inequalities. Skiving permits unused items
and gives each label unit availability in the LP.

\begin{center}
\small
\setlength{\tabcolsep}{4pt}
\begin{tabular}{@{}ll@{}}
\toprule
Result & Declaration in the \texttt{SlotTree} namespace\\
\midrule
Theorems~\ref{th:pair} and~\ref{th:group}: grouping & \texttt{pairing}, \texttt{grouping\_schedule}\\
Theorem~\ref{th:roles}: exact transfer & \texttt{exact\_transfer\_real}\\
Proposition~\ref{prop:half}: half-integral family & \texttt{pair\_count}, \texttt{half\_integral}\\
Examples with gaps one and two & \texttt{first\_example}, \texttt{gap\_two}\\
Theorem~\ref{th:main}: prescribed optimum & \texttt{main\_explicit}, \texttt{main\_at}\\
Contraction towards $1/3$ & \texttt{Realizes.near\_third}\\
Section~\ref{sec:bits}: binary encoding & \texttt{bit\_complexity}, \texttt{Encoding.faithful}\\
Lemma~\ref{lem:completion}: rational lists & \texttt{ThreeLists.complete\_rational}\\
Section~\ref{sec:thresholds}: decoding & \texttt{ThreeLists.decode\_thresholds}\\
Corollary~\ref{cor:volume}: exact volume & \texttt{exact\_volume}, \texttt{volume\_gap\_two}\\
Corollary~\ref{cor:skiving}: skiving stock & \texttt{skiving}, \texttt{exact\_volume\_skiving}\\
\bottomrule
\end{tabular}
\end{center}

\para{Finite proofs.}
For every schedule of positive multiples of $t$ satisfying~\eqref{eq:tgrowth},
Lean proves that the maximum matching size is $k-q$.
In Theorem~\ref{th:roles}, \texttt{discretize\_lists} preserves all
comparisons~\eqref{eq:job}. Lean shifts the lists by $R,R,2R$ before
scaling and rounding to keep entries nonnegative. The real row weights
are unchanged. Lemma~\ref{lem:completion} uses the threshold proof.

\para{The half-integral family.}
For the counts $n_q$ in~\eqref{eq:N}, Lean proves $F(n_q)/q\to1$
and hence $\ce{q/8}/F(n_q)\to1/8$, without adding any items.

\para{Prescribing the size.}
For $n>e$ and integer $t\ge2$, Lean uses $m,j,q$ from
Section~\ref{sec:interpolate} and proves
\[
  10t^2\le\sqrt{\log\log n}
  \quad\Longrightarrow\quad
  \left|\frac{b-n/3}{F(n)}-\frac14\right|\le\frac1t
  \quad\text{for } b=m+\fl{q/8}.
\]
For exact volume the same height suffices: for large $j$ the factor
$3(1+t^2)$ fits in the factor $B$ reserved in the slot count.
The joint theorem uses the same labels for both reflected instances.

\para{Checking the proof.}
Run \texttt{lake build} and then \texttt{lake env lean Verify.lean}.
The latter checks the axiom lists of 48 results. Only
\texttt{propext}, \texttt{Classical.choice} and \texttt{Quot.sound} occur.

\pg
\markright{References}
\section*{Acknowledgement of AI assistance}
OpenAI Codex contributed to the development of the slot-tree
construction and the mathematical proofs, wrote the Lean formalization
and assisted in drafting this manuscript. The Lean development is
independent of the one in~\cite{OAI}.


\begin{thebibliography}{99}
\setlength{\itemsep}{2pt}

\bibitem{DA} I. Doron-Arad.
\href{https://arxiv.org/abs/2611.09447}{Additive $\Omega(\log^*\OPT)$
gap for bin packing with three items per bin}.
arXiv:2611.09447, 2026.

\bibitem{EPR} F. Eisenbrand, D. P\'alv\"olgyi and T. Rothvoss.
\href{https://arxiv.org/abs/1007.2170}{Bin packing via discrepancy of permutations}.
\emph{ACM Transactions on Algorithms} 9(3), Article 24, 2013.

\bibitem{GG} P. C. Gilmore and R. E. Gomory.
\href{https://doi.org/10.1287/opre.9.6.849}{A linear programming approach to the cutting-stock problem}.
\emph{Operations Research} 9(6):849--859, 1961.

\bibitem{HR} R. Hoberg and T. Rothvoss.
\href{https://arxiv.org/abs/1503.08796}{A logarithmic additive integrality gap for bin packing}.
In \emph{SODA}, pp.~2616--2625, 2017.

\bibitem{KK} N. Karmarkar and R. M. Karp.
\href{https://doi.org/10.1109/SFCS.1982.61}{An efficient approximation scheme
for the one-dimensional bin-packing problem}. In \emph{FOCS}, pp.~312--320, 1982.

\bibitem{Marcotte} O. Marcotte.
\href{https://doi.org/10.1016/0167-6377(86)90009-X}{An instance of the cutting stock problem for which the rounding property does not hold}.
\emph{Operations Research Letters} 4(5):239--243, 1986.

\bibitem{Mehta} K. Mehta.
\href{https://doi.org/10.5281/zenodo.24869188}{Unbounded additive gaps in exact-volume three-item bin packing (Lean 4)}. Zenodo, 2026.

\bibitem{NN} A. Newman and A. Nikolov.
\href{https://arxiv.org/abs/1104.2922}{A counterexample to Beck's
conjecture on the discrepancy of three permutations}. arXiv:1104.2922, 2011.

\bibitem{OAI} OpenAI.
\href{https://github.com/openai/math/tree/main/preprints/Additive-hardness-and-unbounded-configuration-gaps-in-bin-packing-September-24-2026}{Additive hardness and unbounded configuration gaps in bin packing}.
Preprint, September 24, 2026.

\bibitem{Rip} A. V. Ripatti.
\href{https://doi.org/10.1007/978-3-031-35305-5_10}{Nested $(2,3)$-instances of the cutting stock problem}.
In \emph{MOTOR 2023}, LNCS 13930, pp.~142--165, Springer, 2023.

\bibitem{LeanArchive} A. Ripatti.
Slot trees and the additive configuration gap in bin packing
(Lean 4 formalization). Version 1.0.0, Zenodo, 2026.
\href{https://doi.org/10.5281/zenodo.25240835}{doi:10.5281/zenodo.25240835}.

\bibitem{Rot} T. Rothvoss.
\href{https://doi.org/10.1109/FOCS.2013.11}{Approximating bin packing within $O(\log\OPT\log\log\OPT)$ bins}.
In \emph{FOCS}, pp.~20--29, 2013.

\bibitem{ST} G. Scheithauer and J. Terno.
\href{https://doi.org/10.1016/0377-2217(95)00022-I}{The modified integer round-up property of the one-dimensional cutting stock problem}.
\emph{European Journal of Operational Research} 84(3):562--571, 1995.

\bibitem{Win} E. Winnington.
\href{https://ewinnington.github.io/posts/MIRDP}{Unbounded integrality gaps and additive hardness for the skiving stock problem}.
Preprint, October 7, 2026.

\bibitem{YTS} R. Yuan, D. Teng and Z. Sun.
\href{https://hexagonmath.org/2610.00395v2}{Additive rounding for LP-tight three-item bin packing}.
Hexagon 2610.00395v2, 2026.
\end{thebibliography}
\end{document}